# A Comparative Review of Strategic Oscillation (SO) and Tabu Search (TS)-Based Methods with Adaptive Large Neighborhood Search (ALNS)

Fred Glover
Entanglement, Inc.
New York, NY, USA
fred@entanglement.ai

Rafael Martí
Department of Statistics and Operations Research, University of València, Spain
rafael.marti@uv.es

Sergio Pérez-Peló
Department of Computer Science, Rey Juan Carlos University, Spain
sergio.perez.pelo@urjc.es

December 20, 2026

We present a comprehensive comparative review of Strategic Oscillation (SO) and Tabu Search (TS)-based methodologies alongside Adaptive Large Neighborhood Search (ALNS). Although the ALNS literature frequently frames its “destroy and repair” cycle as a distinct and novel optimization paradigm, we demonstrate that ALNS is fundamentally a localized variant of a constructive–destructive boundary-crossing strategy introduced by Strategic Oscillation within the Tabu Search framework more than a decade earlier. We first examine the emergence, algorithmic mechanics, and empirical findings of ALNS through four foundational and contemporary studies spanning pickup and delivery routing, general large neighborhood search methodology, commodity-constrained split delivery routing, and time-coupled drone scheduling. Next, we show how SO and related TS-based approaches—including Probabilistic Tabu Search (PTS), Path Relinking (PR), and Scatter Search (SS)—generalize and go beyond ALNS by incorporating structured short- and long-term adaptive memory (recency, transition and residence frequency, persistent attractiveness, marginal conditional validity, and conditional exclusion memory) as well as two-sided feasibility boundary traversal. We further expose recurring methodological distortions in computational comparisons reported across the ALNS literature, including the complete omission of SO/TS baselines, straw-man comparisons against obsolete 1990s TS heuristics, and cross-domain mismatches that yield invalid conclusions. Finally, we examine the implications and structural connections of SO and TS-based strategies for Machine Learning (ML) and Reinforcement Learning (RL), with associated high-impact frontier applications in AI-driven chip design and molecular folding/drug discovery, and identifying ways that the broader AI community can benefit from adaptive memory combinatorial search frameworks.

**Note:** an AI was used in the preparation of this manuscript to provide information about supplemental references for a comparative review of SO, TS-Based strategies, and ALNS.

# 1. Introduction

Combinatorial optimization occupies a central role in operations research, industrial engineering, logistics, scheduling, and modern artificial intelligence. Because realistic decision problems routinely combine NP-hard combinatorial structure with tight operational, temporal, and resource constraints, exact optimization methods often become computationally intractable as problem dimensions scale. Over the past four decades, metaheuristic frameworks have evolved to bridge this gap by balancing intensive exploitation of promising search regions with systematic diversification across disconnected basins of attraction.

A pivotal milestone in this evolution was the introduction of Tabu Search (TS) and Adaptive Memory Programming by Glover and Laguna (1997), which established that intelligent problem solving requires structured memory mechanisms and responsive exploration rather than memoryless random sampling. Among the core components introduced within TS is Strategic Oscillation (SO), a general boundary-crossing strategy that systematically drives a search across critical thresholds—most notably feasibility boundaries or construction levels—by alternating between constructive and destructive phases guided by adaptive memory (Glover and Laguna 1997; Glover 2000). Alongside SO, TS-based methodologies such as Probabilistic Tabu Search (PTS), Path Relinking (PR), and Scatter Search (SS) have repeatedly established state-of-the-art benchmarks across diverse combinatorial domains.

More recently, Adaptive Large Neighborhood Search (ALNS), introduced by Røpke and Pisinger (2006) as a multi-operator extension of Shaw’s Large Neighborhood Search (Shaw 1998), has gained substantial popularity across vehicle routing and scheduling applications. ALNS iteratively applies heuristic “destroy” operators to dismantle part of a current solution and “repair” operators to rebuild it, adaptively weighting operators via historical performance scores. While ALNS publications routinely portray this destroy-and-repair paradigm as an independent and novel metaheuristic architecture, a rigorous structural and historical examination reveals a different picture: ALNS functions as a simplified, localized special case of one-sided Strategic Oscillation that omits the rich adaptive memory structures, two-sided boundary traversals, and trajectory-combination strategies inherent to SO and TS-based methods.

The principal objective of this comparative review is to demonstrate that the strategies underlying SO and TS-based methodologies encompass and substantially extend those embedded in ALNS variants, while also auditing the empirical claims made in prominent ALNS computational studies. The remainder of this manuscript is organized as follows:

- **Section 2 (ALNS Background and Development)** traces the emergence of ALNS as a flexible metaheuristic for complex routing and scheduling problems and conducts a detailed technical review of four representative ALNS references (Røpke and Pisinger 2006; Pisinger and Røpke 2010; Yi et al. 2026; Li et al. 2026), cataloging the optimization problems addressed, their component strategies, and their reported computational findings.
- **Section 3 (SO and TS-Based Methods)** establishes the historical precedence and mathematical generality of Strategic Oscillation and TS-based frameworks (Glover and Laguna 1997; Glover 2000), illustrating their superior empirical performance across recent NP-hard benchmarks (García-Martínez et al. 2014; Lozano et al. 2014; Wang et al. 2018; Wu et al. 2019; Wei et al. 2023; Cavero et al. 2024). This section demonstrates why ALNS’s randomized and heuristic repair procedures are less effective instances of PTS and SO constructive memory processes and exposes distortions in computational comparisons between ALNS and TS-based approaches.
- **Section 4 (Implications and Connections with Machine Learning and Reinforcement Learning)** explores how the adaptive memory and boundary-crossing principles of SO and TS-based methods directly address core bottlenecks in ML and RL, examines high-impact applications in AI-driven chip design and molecular folding/drug discovery, and explains why the AI community needs SO and TS-based paradigms.

- **Section 5 (Conclusion)** synthesizes the primary findings of Sections 3 and 4, recognizing the practical value of ALNS studies in demonstrating the broad applicability of destructive–constructive search while charting a research agenda built on the more powerful foundations of SO and TS-based methods.

The thesis of this Review is that it can be useful to remove misconceptions from the literature, but more important is to provide awareness of overlooked ideas that can be a source of improved optimization methods.

An Appendix to this paper contains extracts from the TS book Glover and Laguna (1997) to clarify the relationship between SO and ALNS and provide information that can be a foundation for future advances.

## 2. ALNS Background and Development

Large Neighborhood Search (LNS) was proposed by Shaw (1998) to overcome the myopic behavior of traditional small-move local search heuristics (such as 2-opt or single-customer relocation) on tightly constrained vehicle routing problems. Rather than enumerating small neighborhoods explicitly, LNS implicitly defines a large neighborhood through a single removal (destroy) heuristic and a reinsertion (repair) procedure—originally a truncated branch-and-bound search—coupled with a descent acceptance rule. Building on this ruin-and-recreate concept, Røpke and Pisinger (2006) introduced Adaptive Large Neighborhood Search (ALNS), which replaces the single destroy/repair pair with competing portfolios of fast heuristic destroy and repair operators selected probabilistically via an adaptive roulette-wheel mechanism, typically embedded inside a Simulated Annealing (SA) acceptance framework.

Over the past two decades, ALNS has emerged as a widely adopted metaheuristic across routing, logistics, maritime operations, and resource-constrained scheduling. Its appeal stems from modular implementation and its ability to rearrange 30–40% of decision elements in a single iteration, enabling transitions between distant feasible solutions that small neighborhoods struggle to bridge. Three of the four core ALNS references examined below (Røpke and Pisinger 2006; Yi et al. 2026; Li et al. 2026) document substantial computational success on challenging optimization domains, while the fourth (Pisinger and Røpke 2010) formalizes the general methodological architecture of LNS and ALNS.

Importantly, however, as will be demonstrated in Section 3, the constructive–destructive search mechanisms employed across these ALNS variants are predated by Strategic Oscillation and TS-based strategies that are more general. Moreover, the computational comparisons involving TS-based algorithms reported in these ALNS studies will be shown in Section 3.4 to rely on baselines that lead to distorted conclusions.

### 2.1 ALNS Variants: Problems Addressed, Fundamental Strategies, and Computational Results

Table 1 provides a consolidated overview of the four ALNS references analyzed in this section, followed by a detailed examination of each work.

**Table 1:** Overview of the four core ALNS references analyzed in this comparative review.

| Reference | Problem Domain | Core ALNS Component Strategies | Computational Scope & Key Findings |
| --- | --- | --- | --- |
| Røpke and Pisinger (2006) | Pickup and Delivery Problem with Time Windows (PDPTW) | 3 destroy operators (Shaw, Random, Worst); 5 parallel insertion heuristics (Greedy, Regret-2/3/4/$m$) with adaptive objective | 354 Li–Lim instances (100–1000 locs.) + 48 multi-depot instances; improved >50% |

**Table 1:** Overview of the four core ALNS references analyzed in this comparative review.

| Reference | Problem Domain | Core ALNS Component Strategies | Computational Scope & Key Findings |
| --- | --- | --- | --- |
| | | noise; segment-based roulette wheel (100-iter. segments, $\sigma_1$, $\sigma_2$, $\sigma_3$, reaction factor $r$, hash table); SA acceptance; 2-stage vehicle minimization. | and matched/improved 80% of Li–Lim best-knowns; outperformed simple LNS and BH heuristic. |
| Pisinger and Røpke (2010) | General LNS/ALNS Methodology (TSP, CVRP, VRPTW, Scheduling) | Formalizes LNS/ALNS within VLSN; implicit destroy–repair / fix–optimize neighborhoods; per-iteration exponential smoothing weights $\rho_a^- = \lambda\rho_a^- + (1 - \lambda)\psi$ ($\omega_1, \ldots, \omega_4$); time normalization; history-based destroy; coupled neighborhoods. | Methodological survey (no new experimental trials); synthesizes routing and scheduling literature demonstrating ALNS robustness. |
| Yi et al. (2026) | Commodity Constrained Split Delivery VRPTW (C-SDVRPTW) | Nested variants ALNS-UC and CALNS-UC: 4 destroy (Random, Route, Shaw, Worst) and 2 repair (Greedy, Regret-3); cached vehicle capacities, prefix-cached suffix-only TW checks, selective route-evaluation caching; customer-centric candidate position aggregation; Metropolis SA. | 216 Solomon-derived instances (20–100 cust., 2–20 commodities); CALNS-UC best Average in 46/54 medium and 35/36 large cases; up to 33.40% Best improvement over standard ALNS. |
| Li et al. (2026) | Time-Coupled Drone Scheduling Problem (TCDSP) | Dantzig–Wolfe set-covering RMP + Two-Phase ALNS pricing solver: Phase 1 sequence adjustment (Random, $\theta$-guided, weight-guided destroy; Random, threshold-guided, time-greedy repair) and Phase 2 time adjustment (Random, efficiency-based destroy; constraint-based repair); SA + $R_t^{5310}$ sliding-window weights; conflict branching; online TBC. | 5 Hong Kong ECA scenarios (5–25 vessels, 10 Monte Carlo runs); 0.95%–1.30% gap to final RMP-LP in 0.12–1.16 s; outperformed LR, TS, IG, and exact LC (for $\lvert V \rvert \geq 15$). |

### 2.1.1 Foundational ALNS for the Pickup and Delivery Problem with Time Windows

**Problem Addressed and Applications.** Røpke and Pisinger (2006) present the earliest foundational formulation of ALNS, targeting a rich variant of the Pickup and Delivery Problem with Time Windows (PDPTW) inspired by real-world transportation of raw materials and goods between production facilities of a major Danish food manufacturer. The problem comprises $n$ transportation requests (each pairing a pickup node $i \in P$ and delivery node $i + n \in D$ with service times $s_i$, hard time windows $[a_i, b_i]$, and load quantities $l_i$) and $m$ capacity-constrained vehicles ($C_k$) operating between heterogeneous start and end terminals ($\tau_k, \tau'_k$). Additional practical features include *special requests* restricted to vehicle subsets $K_i \subseteq K$ and a virtual *request bank* ($z_i \in \{0, 1\}$) holding unscheduled requests. The objective minimizes a weighted sum of total travel distance, total vehicle elapsed time, and unscheduled requests:

$$\min \quad \alpha \sum_{k \in K} \sum_{(i,j) \in A} d_{ij}\, x_{ijk} + \beta \sum_{k \in K} (S_{\tau'k,k} - a_{\tau k}) + \gamma \sum_{i \in P} z_i, \tag{1}$$

where $\gamma$ is assigned a large penalty to encourage full service.

**Component Strategies.** In contrast to earlier LNS implementations that paired a single destroy operator with truncated branch-and-bound repair under strict descent (Shaw 1998; Bent and Van Hentenryck 2004), Røpke and Pisinger (2006) introduce three architectural modifications:

1. *Competing Destroy and Repair Portfolios:* Each iteration removes $\rho$ requests ($4 \leq \rho \leq \min(100, \xi n)$, tuned to $\xi = 0.4$) using one of three removal heuristics: (i) *Shaw removal*, which removes mutually similar requests according to a normalized four-term relatedness measure $R(i, j)$ weighting pickup/delivery distance ($\phi = 9$), visit-time proximity ($\chi = 3$), load difference ($\psi = 2$), and shared feasible vehicles ($\omega = 5$), randomized via determinism exponent $p = 6$; (ii) *Random removal* (equivalent to Shaw removal with $p = 1$); and (iii) *Worst removal*, which removes requests with high marginal cost $\text{cost}(i, s) = f(s) - f_{-i}(s)$ randomized by $p_{\text{worst}} = 3$. Reinsertion relies on five parallel construction heuristics: *Basic greedy* (Regret-1) and *Regret-k* heuristics for $k \in \{2, 3, 4, m\}$, which maximize look-ahead regret $\sum_{j=1}^{k} (\Delta f_{i,xij} - \Delta f_{i,xi1})$ to prioritize constrained requests early.

2. *Adaptive Weight Adjustment and Objective Noise:* Removal and insertion operators are selected independently via roulette-wheel probabilities $w_j / \sum_{i=1}^{k} w_i$. The 25,000-iteration search is partitioned into segments of 100 iterations; operator scores $\pi_i$ reset each segment and accumulate rewards $\sigma_1 = 33$ (new global best), $\sigma_2 = 9$ (unvisited improving solution), or $\sigma_3 = 13$ (unvisited deteriorating accepted solution), with visited solutions filtered via a hash table. Segment weights update according to

$$w_{i,j+1} = w_{i,j}(1 - r) + r\,(\pi_i / \theta_i), \tag{2}$$

3. where $\theta_i$ counts invocations of operator $i$ in segment $j$ and $r = 0.1$ is the reaction factor. To counter myopic insertion behavior, uniform noise in $[-\text{maxN}, \text{maxN}]$ (with $\text{maxN} = \eta \max_{i,j} d_{ij}$, $\eta = 0.025$) creates modified insertion costs $C' = \max\{0, C + \text{noise}\}$, with the adaptive layer choosing between clean and noisy insertions.

4. *Simulated Annealing Acceptance and Two-Stage Vehicle Minimization:* Worse candidate solutions $s'$ are accepted with probability $\exp(-(f(s') - f(s))/T)$, where $T_{\text{start}}$ is calibrated so a $w = 5\%$ worse initial solution (with $\gamma = 0$) is accepted with probability 0.5, cooled via $T \leftarrow c \cdot T$ ($c = 0.99975$). For homogeneous-fleet benchmarks prioritizing fleet size, a two-stage procedure iteratively drops one route into the request bank and runs LNS (with elevated $w = 0.35$, $c = 0.9999$ and total budget $\Phi = 25{,}000$) before minimizing travel distance in Stage 2.

**Computational Findings.** Evaluated on 354 benchmark instances of Li and Lim (2001) (100 to 1,000 locations) and 48 newly generated multi-depot, special-request instances (50 to 500 requests), ALNS consistently outperformed the best single-operator LNS configuration (Shaw removal + Regret-4 + noise) across all problem sizes, achieving lower average gaps (e.g., 0.19%–2.36% vs. 0.50%–4.29% on Li–Lim benchmarks), zero feasibility failures (vs. 3 failures for LNS), and faster runtimes because random and worst removal execute faster than Shaw removal. On the 48 new instances, ALNS found 35 best-known solutions versus 14 for LNS. Under two-stage vehicle minimization, ALNS outperformed the two-stage hybrid of Bent and Van Hentenryck (2003), strictly improving previously best-known literature solutions on more than 50% of instances (190/354 in standard 5- or 10-run tests; 218/354 across parameter experiments) and matching or improving at least 80% (284/354 standard; 332/354 overall).

### 2.1.2 General Methodological Formalization of LNS and ALNS

**Problem Addressed and Applications.** Pisinger and Røpke (2010) provide a formal methodological exposition of LNS and ALNS in the *Handbook of Metaheuristics*, using the Traveling Salesman Problem (TSP) and Capacitated Vehicle Routing Problem (CVRP) as canonical illustrations while surveying applications across Vehicle Routing Problems with Time Windows (VRPTW), PDPTW, single-mode and cumulative scheduling, job-shop scheduling, technician scheduling, Resource-Constrained Project Scheduling Problems (RCPSP), and capacitated dynamic lot sizing.

**Component Strategies.** The chapter situates LNS inside the broader class of Very Large Scale Neighborhood Search (VLSN) algorithms (Ahuja et al. 2002), distinguishing it from Ahuja et al.’s three standard VLSN classes: (1) variable-depth methods such as Lin–Kernighan (Lin and Kernighan 1973) and ejection chains (Glover 1992), (2) network-flow improvement neighborhoods (cyclic exchanges, path exchanges, assignment/matching neighborhoods), and (3) efficiently solvable special cases (such as Halin graphs). In LNS, the neighborhood $N(x)$ is defined implicitly by applying a stochastic destroy operator $d(\cdot)$ followed by a repair operator $r(\cdot)$—yielding temporary solution $x^t = r(d(x))$—which the authors note can alternatively be interpreted as a *fix/optimize* cycle when repair is performed by mixed-integer programming (MIP) or constraint programming (CP) solvers.

For ALNS, Pisinger and Røpke (2010) generalize the adaptive mechanism using destroy and repair sets $\Omega^-$ and $\Omega^+$ with weight vectors $\rho^-$ and $\rho^+$ updated after each iteration via exponential smoothing:

$$\rho_a^- = \lambda\rho_a^- + (1 - \lambda)\psi, \quad \rho_b^+ = \lambda\rho_b^+ + (1 - \lambda)\psi, \tag{3}$$

where $\lambda \in [0, 1]$ is a decay parameter and the iteration score $\psi \in \{\omega_1, \omega_2, \omega_3, \omega_4\}$ ($\omega_1 \geq \omega_2 \geq \omega_3 \geq \omega_4 \geq 0$) rewards new global bests, improving moves, accepted moves, and rejected moves, respectively. They further recommend normalizing $\psi$ by operator runtime when fast heuristics are mixed with expensive repair subroutines, and discuss four canonical destroy archetypes—random, worst/critical, related (Shaw), and history-based destroy—alongside coupled neighborhoods ($K_i \subseteq \Omega^+$), parallel versus sequential subproblem construction, and connections to Variable Neighborhood Search (VNS) and hyper-heuristics.

**Computational Findings.** Because Pisinger and Røpke (2010) is a methodological survey, it reports no original computational experiments. Rather, it synthesizes prior empirical literature to argue that ALNS excels on partitioning-structured problems (such as VRP, bin packing, and generalized assignment), while cautioning that large neighborhoods are no guarantee of superiority and that hybrid combinations of small and large neighborhoods often yield stronger outcomes.

### 2.1.3 Improved ALNS for the Commodity Constrained Split Delivery VRPTW

**Problem Addressed and Applications.** Yi et al. (2026) formulate and solve the Commodity Constrained Split Delivery Vehicle Routing Problem with Time Windows (C-SDVRPTW), motivated by multi-commodity batch distribution in logistics and perishable or specialized supply chains. Each customer $i \in S_c$ requests a subset of commodities $m \in M$ with demand $q_{im}$ and must be served within a hard time window $[e_i, d_i]$. Different commodities for the same customer may be delivered by separate vehicles (split delivery), but each individual customer–commodity demand must be delivered indivisibly in a single visit. Moreover, each customer–commodity pair carries a soft penalized deadline $l_{im} \leq d_i$; arriving before $e_i$ incurs waiting cost $\beta(e_i - t_{ik}^m)$, while starting service in $(l_{im}, d_i]$ incurs tardiness cost $\beta(t_{ik}^m - l_{im})$. The MILP model minimizes total cost $TC = Z_1 + Z_2 + Z_3$ combining fixed vehicle usage cost ($Z_1$), travel cost ($Z_2$), and service waiting/tardiness cost ($Z_3$).

**Component Strategies.** Representing each customer–commodity pair as an independent insertion unit generates severe computational bottlenecks during ALNS repair due to redundant full-route feasibility scans and repeated evaluations of equivalent customer-level positions. To resolve these two inefficiencies separately, Yi et al. (2026) develop two nested algorithms:

1. *ALNS with Update and Constraint (ALNS-UC):* Retains four destroy operators (Random, Route, Shaw, and Worst removal; $p_d = 2$, $n_d^{\min} = 1$, $n_d^{\max} = 20$, max destruction ratio $\eta = 0.1$) and two repair operators (Greedy and Regret-3), guided by Metropolis SA ($T = 100$, $\alpha = 0.9995$) and segment roulette-wheel updates ($p_u = 20$, $r_1 = 5$, $r_2 = 3$, $r_3 = 1$, smoothing $r = 0.2$). Its innovation lies in three acceleration structures: (i) cached remaining vehicle capacities $C_k^d = C_k^0 + Q_k^m$ for $O(1)$ route rejection; (ii) prefix-cached time-window checking that validates only the route suffix after a candidate insertion position; and (iii) a route-evaluation caching mechanism that recalculates insertion costs only for the single route modified in the preceding insertion step.

2. *Customer-Centric ALNS-UC (CALNS-UC):* A nested extension of ALNS-UC that maps each customer–commodity-indexed route $n$ to an aggregated customer-based route $n'$ during candidate generation, evaluating equivalent positions between consecutive customer blocks only once (for example, collapsing eight commodity-level insertion slots into four customer-level slots) while keeping each removed customer–commodity demand as an independent insertion unit.

**Computational Findings.** Testing was performed on 216 C-SDVRPTW instances constructed from 18 base Solomon VRPTW benchmarks across small ($n = 20$, $M = 2$; 36 instances, 100 s limit), medium ($n \in \{40, 60, 80\}$, $M = 10$; 108 instances, 200–800 s), and large ($n = 100$, $M \in \{10, 20\}$; 72 instances, 1600 s) scales, with 10 independent runs per instance and Mann–Whitney $U$ significance testing. Against Gurobi (7200 s limit), which proved optimality on 10/36 small instances, standard ALNS and ALNS-UC recovered all 10 proven optima and matched or improved Gurobi’s upper bound on 35/36 cases. Across 126 representative instances in Section 5.2 of Yi et al. (2026), standard ALNS ranked first in Best solution on 88 instances and Average solution on 103 instances compared to LNS, VNS, SA, and a TS baseline. Against standard ALNS and two 2025 ALNS variants (ALNS-MSTRA and ALNS-MDO), CALNS-UC delivered the strongest scalability: it won 46/54 Average and 29/54 Best results on medium instances, and 35/36 Average and 31/36 Best results on large instances, reducing Best total cost relative to standard ALNS by up to 33.40% (R105) and 33.15% (RC101) when $M = 20$.

### 2.1.4 ALNS-Accelerated Column Generation for Time-Coupled Drone Scheduling

**Problem Addressed and Applications.** Li et al. (2026) address the Time-Coupled Drone Scheduling Problem (TCDSP) for real-time vessel emission monitoring within maritime Emission Control Areas (ECAs). A port-based drone cruising at speed $v_0$ must inspect $n$ continuously moving vessels (each with predictable trajectory $(x_i(t), y_i(t))$ and priority weight $\lambda_i \in [0, 1]$) exactly once and return within a fixed horizon $T_{\max}$. Unlike classical drone routing models assuming static targets and fixed service times, the TCDSP jointly optimizes both the discrete inspection sequence $\Pi$ and continuous monitoring durations $d_i \in [t_{\min}, t_{\max}]$ to maximize total weighted monitoring time $\sum_{i=1}^{n} \lambda_{\pi i} d_{\pi i}$, where inter-vessel transit times $\tau_{i,j}(t)$ depend nonlinearly on real-time departure epochs.

**Component Strategies.** The authors first establish three theoretical results: under drone speed superiority ($v_0 > \max_{s,t} \|v_s(t)\|$), optimal schedules are strictly non-delay (Proposition 1 and Corollary 1); for any fixed sequence, KKT conditions yield a positional threshold structure ($\Lambda_i^L$, $\Lambda_i^U$) fixing high-priority durations at $t_{\max}$ and low-priority durations at $t_{\min}$ (Theorem 1); and TCDSP is NP-complete via reduction from the Hamiltonian Cycle Problem (Theorem 2). Exploiting these insights, they reformulate TCDSP via Dantzig–Wolfe decomposition into a set-covering Restricted Master Problem (RMP) whose dual variables ($\theta_i \geq 0$ for vessel coverage and $\nu \leq 0$ for the $T_{\max}$ constraint) guide a *Two-Phase ALNS* pricing solver to discover paths with positive reduced cost $\bar{c}_r = c_r - \sum_{i \in r} \theta_i + \nu T_r > 0$:

1. *Phase 1 (Sequence Adjustment):* Employs three destroy operators—*Random removal*, *$\theta$-guided removal* (evacuating vessels with highest dual coverage cost $\theta_i$), and *Weight-guided removal* (removing vessels with smallest marginal net benefit $\lambda_i - \theta_i$)—paired with three repair operators—*Random insertion*, *Threshold-guided insertion* (placing vessels by $(\lambda_i - \theta_i)/(1 + \delta)^{n-p}$), and *Time-greedy insertion*. Monitoring durations are then initialized using Theorem 1’s threshold bounds.

2. *Phase 2 (Time Adjustment):* Uses two destroy operators—*Random perturbation* ($\Delta \sim U[0, 0.2t_{\max}]$) and *Efficiency-based adjustment* (reducing duration for vessels with lowest per-unit net benefit $U_i = (\lambda_i - \theta_i)/d_i$)—and one *Constraint-based insertion* repair operator that trims minimum-$U_i$ vessels when $T_{\max}$ is exceeded or extends maximum-$U_i$ vessels when slack exists.

Operator probabilities update via an $R_t^{5310}$ sliding-window reward scheme ($W = 10$, $\sigma \in \{5, 3, 1, 0\}$) inside an SA loop ($T_0 = 10$, $\alpha = 0.95$). Fractional RMP solutions are resolved via heuristic branching on the vessel pair $(i, j)$ with precedence probability $f_{i,j}$ closest to 0.5. For environmental uncertainty (wind/currents), an online time-budget compensation (TBC) rule absorbs arrival delays locally without recomputation.

**Computational Findings.** Tested across five simulated Hong Kong port ECA scenarios (V5T150 through V25T750, spanning 5 to 25 vessels and 150 to 750-minute horizons) over 10 Monte Carlo runs with a 7200 s limit, ALNS-CG achieved relative gaps of only 0.95%–1.30% from the final RMP linear relaxation in 0.12 s–1.16 s. Exact label-correcting (LC) solved only small instances ($|V| \leq 10$) before hitting the 7200 s limit for $|V| \geq 15$, while ALNS-CG outperformed Lagrangian relaxation (LR), Iterated Greedy (IG), and a TS baseline in solution quality (e.g., 245.85 vs. 239.94 for TS on V25T750) and beat TS in runtime (1.16 s vs. 1.25 s). Ablation experiments confirmed that omitting Phase 2 time adjustment degraded V25T750 quality by 3.22% and that standalone ALNS without dual-variable column generation exhibited significantly worse quality and higher variance. Under 10% speed perturbations, TBC contained performance loss to 6.96% (V15T450) and 9.57% (V20T600), compared with over 10% loss under open-loop execution.

# 3. SO and TS-Based Methods

## 3.1 Historical Precedence and Generality of Strategic Oscillation

Strategic Oscillation (SO) was introduced by Fred Glover before the emergence of either LNS (Shaw 1998) or ALNS (Røpke and Pisinger 2006), originating in early surrogate-constraint and integer programming heuristics (Glover 1977) and formalized comprehensively in Section 4.4 of Glover and Laguna (1997). As defined by Glover and Laguna (1997), SO operates by orienting search trajectories in relation to a *critical level* or *oscillation boundary*—typically a feasibility boundary, a resource threshold, or a stage of solution construction where conventional heuristics stop. Rather than halting at that boundary, SO alters its move-selection rules to cross the boundary to a controlled depth, turns around, and moves back across the boundary from the opposite direction, repeatedly tracing distinct trajectories through high-value boundary regions.

Crucially, Glover and Laguna (1997) and Glover (2000) distinguish two overarching realizations of SO:

1. *One-Sided Strategic Oscillation (Constructive–Destructive Oscillation):* Applied to constructive neighborhoods, the search alternates between a constructive phase (building up to a critical level of completeness or feasibility) and a destructive phase (dismantling a variable portion of the solution below the critical level before reconstructing anew). Six years before Røpke and Pisinger (2006) coined ALNS, Glover (2000) explicitly noted that one-sided SO alternates constructive and destructive phases that dismantle solutions to variable depths—including deep oscillation patterns destroying large portions of a solution, with multi-start emerging as the extreme limit where “large” equals “all.”
2. *Two-Sided Strategic Oscillation (Feasible–Infeasible Boundary Crossing):* The search penetrates strictly *beyond* the feasibility boundary into infeasible territory (for example, exceeding knapsack capacities, relaxing disjunctive conflicts, or allowing intermediate degree/routing violations), explores structurally superior configurations inaccessible through feasible moves alone, and then applies tailored recovery rules to re-enter feasibility along an improved trajectory.

Viewed through this lens, the ALNS “destroy and repair” paradigm is not a novel metaheuristic architecture; it is a restricted instantiation of one-sided constructive–destructive Strategic Oscillation. The “request bank” introduced in Røpke and Pisinger (2006) and the “fix/optimize” interpretation in Pisinger and Røpke (2010) represent elementary partial-assignment excursions beneath the completeness boundary, without exploiting two-sided infeasible region traversal or full adaptive memory guidance.

### 3.2 Adaptive Memory, Probabilistic Tabu Search, and Beyond ALNS

The fundamental gap between ALNS and SO/TS-based frameworks lies in how decisions are guided during both the destructive and constructive phases. While ALNS tracks only coarse, operator-level performance weights (via roulette-wheel scores $\sigma_i$ or $\omega_i$) and relies primarily on randomized or myopic greedy/regret rules at the decision-variable level, SO and TS-based methods exploit fine-grained *element-level* and *attribute-level* adaptive memory (Glover and Laguna 1997; Glover 2000):

- **Recency and Dual Frequency Memories:** Tabu Search distinguishes short-term recency memory (preventing immediate cycling via dynamic or adaptive tabu tenures) from long-term frequency memory, which tracks both *transition frequencies* (how often a variable changes state) and *residence frequencies* (how often an attribute resides in visited or elite solutions) (Glover and Laguna 1997). In SO, destructive phases consult frequency memory to selectively unassign entrenched or historically unproductive elements, while constructive phases blend objective evaluations with frequency-based incentives and penalties to drive purposeful diversification rather than blind randomness.
- **Persistent Attractiveness and Marginal Conditional Validity:** Going beyond the foundations of Glover and Laguna (1997), Glover (2000) formalizes two powerful search principles for constructive–destructive SO. The *Principle of Persistent Attractiveness* identifies elements that repeatedly rank highly under a component evaluator $E(s, r)$ across early construction steps (weighted by declining step influence) yet have remained persistently unselected within a given search phase; prioritizing these elements systematically uncovers high-quality alternative structures without random guesswork. The companion principle of *Marginal Conditional Validity* recognizes that an element’s true utility is conditioned on the partial structure already assembled, motivating dynamic re-evaluation and structured look-ahead rather than static, myopic rankings.
- **Conditional Exclusion Memory:** Glover (2000) also introduces *conditional exclusion memory*, a neglected yet potent mechanism that forbids specific subsets of assignments conditioned on the presence of other active elements. Unlike the solution-level hash table in Røpke and Pisinger (2006)—which can only detect exact duplicate solutions after they are completely reconstructed—conditional exclusion memory actively steers constructive trajectories away from unproductive attribute combinations *during* reconstruction.
- **Superiority of Probabilistic Tabu Search (PTS) over Randomized ALNS Repair:** ALNS variants frequently attempt to escape myopic insertion heuristics by adding uniform random noise to insertion costs (Røpke and Pisinger 2006) or performing random removals/insertions (Yi et al. 2026; Li et al. 2026). As analyzed in Chapter 7 of Glover and Laguna (1997), such ad hoc randomization is a less general and less effective specialization of *Probabilistic Tabu Search (PTS)*. Rather than applying uniform noise or memoryless sampling, PTS computes non-uniform selection probabilities directly from memory-modified move evaluations—incorporating tabu status, residual tenure, recency/frequency penalties, and influence measures—concentrating probability mass over near-best, strategically informed candidates. Similarly, deterministic ALNS repair operators (such as greedy or regret-$k$ insertions) lack the conditional memory awareness and multi-pass adaptability of SO’s adaptive-memory constructive procedures (Glover 2000).
- **Path Relinking (PR) and Scatter Search (SS):** Beyond single-trajectory oscillation, TS-based frameworks integrate *Path Relinking* (Section 4.5 of Glover and Laguna 1997) and *Scatter Search* (Section 9.3 of Glover and Laguna 1997). PR systematically explores trajectories connecting initiating and guiding elite solutions drawn from a diverse Reference Set, while SS orchestrates structured combinations of high-quality and diverse solutions followed by memory-guided improvement. ALNS lacks any native mechanism for combining attributes across elite solutions.

Table 2 summarizes these structural differences between ALNS and SO/TS-based frameworks.

**Table 2:** Structural comparison of ALNS versus Strategic Oscillation and TS-based frameworks.

| Dimension | ALNS Paradigm | SO and TS-Based Paradigm |
| --- | --- | --- |
| **Boundary Strategy** | Restricted one-sided partial destruction (incomplete to feasible); candidate solutions generally forced feasible at iteration end. | General one-sided and two-sided oscillation across critical levels and feasibility boundaries (deep infeasible excursions + tailored recovery). |
| **Memory Granularity** | Coarse operator-level weights ($\sigma_i$ / $\omega_i$) updated via roulette wheel; optional exact-solution hash table. | Multi-tiered attribute/variable-level adaptive memory: recency (adaptive tabu tenures), transition & residence frequency, conditional exclusion memory. |
| **Destructive Phase** | Randomized, cost-myopic (worst), or local relatedness (Shaw) removal; limited static history heuristics. | Frequency-driven unassignment, conditional exclusion, and critical-level penetration exploiting long-term search history. |
| **Constructive / Repair Phase** | Myopic greedy/regret-$k$ insertions, uniform cost noise, or isolated MIP/CP subproblem calls. | Adaptive-memory constructive rules exploiting persistent attractiveness, marginal conditional validity, and PTS evaluation-weighted probabilities. |
| **Diversification & Recombination** | Simulated annealing temperature schedule and uniform noise injection; single-trajectory search. | Purposeful responsive exploration, multi-pass adaptive memory, Path Relinking (PR) trajectories, and Scatter Search (SS) reference-set combination. |

### 3.3 Empirical Evidence of SO and TS-Based Effectiveness

A substantial body of computational research confirms that SO and TS-based frameworks achieve state-of-the-art performance across notoriously hard combinatorial optimization problems, often outperforming complex evolutionary, swarm, and iterated-greedy competitors:

- **Quadratic Multiple Knapsack Problem (QMKP):** García-Martínez et al. (2014) apply Strategic Oscillation to the QMKP, in which items with pairwise interaction profits are assigned exclusively to capacity-constrained knapsacks. Their SO framework iteratively executes three coordinated stages: an oscillation phase exploring both feasible and infeasible regions across the capacity boundary, a local optimization operator improving each newly generated candidate, and memory-guided restart strategies upon stagnation. Across 60 standard benchmark instances, SO effectively exploits domain-specific structure and achieves solution quality superior to leading genetic, swarm intelligence, and iterated greedy methods.
- **Quadratic Minimum Spanning Tree Problem (QMSTP):** Lozano et al. (2014) design a Tabu Search algorithm incorporating one-sided constructive–destructive Strategic Oscillation for the QMSTP, where edge-pair interaction costs render standard spanning-tree methods ineffective. Critically, Lozano et al. (2014) explicitly analyze the structural commonalities between constructive–destructive SO and the more recently popularized Iterated Greedy (IG) methodology—which shares the same ruin-and-recreate skeleton as LNS/ALNS—and demonstrate empirically that embedding TS memory structures yields decisive gains on complex problem instances compared to memoryless counterparts and leading metaheuristics.

- **Bipartite Boolean Quadratic Programming with Partitioned Variables (BQP-PV):** Wang et al. (2018) propose an Adaptive Tabu Search with Strategic Oscillation (ATS-SO) structured as a multi-pass framework. Each pass combines an initial constructive phase, an adaptive TS intensification phase (integrating four complementary move operators with an adaptive tabu tenure management mechanism that eliminates manual tenure tuning), and a frequency-driven SO diversification phase triggered upon reaching a critical solution. The SO phase destructively unassigns variable subsets using frequency memory and reconstructs assignments by combining frequency memory with problem-specific knowledge. Across five benchmark classes, ATS-SO discovered 13 new improved best-known solutions and matched the best-known solution on *every* remaining instance, whereas no previous method matched all prior bests; statistical tests confirmed significant outperformance over state-of-the-art competitors.
- **Bipartite Boolean Quadratic Programs (BBQP) with Path Relinking:** Wu et al. (2019) introduce three advanced TS algorithms for the general BBQP—a unified model encompassing maximum weight-induced subgraph, maximum weight biclique, matrix factorization, and bipartite max-cut problems. Two algorithms combine TS with destructive–constructive SO (SO-TS) to guide exploration into promising unvisited regions, while the third embeds SO-TS as an improvement engine inside a Path Relinking (PR) framework. Experimental evaluations show that all three algorithms are highly competitive and that combining SO-TS with PR discovers new best solutions for *two-thirds* of the large benchmark instances while matching all remaining previous best-known solutions.
- **Disjunctively Constrained Knapsack Problem (DCKP):** Wei et al. (2023) present a Responsive Strategic Oscillation Algorithm (RSOA) for the NP-hard DCKP, which imposes pairwise incompatibility constraints on knapsack items. RSOA integrates feasible local search with a two-sided strategic oscillation search equipped with a responsive filtering strategy along the feasible/infeasible boundary, supplemented by frequency-based perturbation to escape deep local traps. Evaluated across two benchmark suites totaling 6,340 instances plus 21 real-world daily photograph scheduling instances, RSOA discovered 39 new lower bounds and matched all remaining best-known results.
- **Strategic oscillation tabu search for improved hierarchical graph drawing**: Cavero et al. (2024) introduce the MS-SOS algorithm that joins TS and SO for drawing hierarchical graphs, one of the most widely used drawing standards. MS-SOS is compared with the two best previous state-of-the-art methods in the literature: the Gurobi Mathematical Model (MM) and the Multi-Start Tabu Search (MS-TS) on 350 test instances. For the medium and large instances. Gurobi was unable to find a single feasible solution within the allotted solution time and so the MM approach was removed from the comparison. The MS-SOS method found better solutions in an order of magnitude less time than MS-TS, reaching the best solution for all the instances under consideration, while MS-TS was unable to find any of these best solutions.

Notably, as observed from comparing García-Martínez et al. (2014), Lozano et al. (2014), Wang et al. (2018), Wu et al. (2019), Wei et al. (2023), and Cavero et al. (2024) against the broader theoretical toolkit in Glover and Laguna (1997) and Glover (2000), none of these empirical studies yet incorporates the *complete* suite of adaptive memory mechanisms—such as persistent attractiveness, marginal conditional validity, conditional exclusion memory, and advanced PTS/SS/PR integrations simultaneously. Consequently, even stronger performance gains remain attainable through fuller exploitation of the SO and TS-based paradigm.

### 3.4 Critical Analysis of Computational Distortions in the ALNS Literature

Despite frequent claims of algorithmic superiority in ALNS publications, a careful audit of the computational testing protocols reveals methodological flaws when ALNS is evaluated against—or fails to be evaluated against—SO and TS-based strategies. These distortions fall into three recurring patterns:

complete omission of SO/TS comparisons, “straw-man” comparisons against obsolete TS implementations, and cross-domain mismatches. Table 3 summarizes this audit across both the four core ALNS references and additional prominent ALNS works.

**Table 3:** Audit of SO and TS-based comparisons in prominent ALNS literature.

| ALNS Study | Reference to SO | TS Baseline Tested | Methodological Distortion / Limitation |
| --- | --- | --- | --- |
| Røpke and Pisinger (2006) | None | None (cites TS papers only in review) | No recognition of SO lineage; zero experimental comparisons against SO or TS-based methods. |
| Pisinger and Røpke (2010) | None (cites ejection chains only) | None (survey chapter) | Treats destroy–repair as distinct from TS/SO; omits discussion of SO’s constructive–destructive precedence. |
| Yi et al. (2026) | None | Potvin et al. (1996) (1996 VRPTW TS) | *Straw-man comparison:* pits 2026 ALNS against a 30-year-old basic TS, ignoring adaptive-memory TS/SS frameworks such as Russell and Chiang (2006). |
| Li et al. (2026) | None | Zhou et al. (2024) (Hybrid Flow Shop TS+PR) | *Domain mismatch / category error:* adapts a hybrid flow shop scheduling algorithm to moving-vessel drone scheduling, misrepresenting TS+PR capability. |
| Pisinger and Røpke (2007); Demir et al. (2012); Sacramento et al. (2019); Voigt (2025) | None | None (MIP / internal ALNS comparisons only, or legacy literature tables) | Representative broader pattern in ALNS literature: benchmarks against exact MIP solvers or internal ALNS variants while omitting modern SO/TS-based competitors. |

### 3.4.1 Omission of Strategic Oscillation and TS Testing in Foundational ALNS Papers

In the seminal ALNS study of Røpke and Pisinger (2006), the authors cite several prior TS heuristics for PDPTW and VRPTW in their literature review (including Nanry and Barnes (2000), Li and Lim (2001), Lau and Liang (2001), Gendreau et al. (1998), and Cordeau et al. (2001)), yet provide no analysis of how ALNS relates conceptually to Tabu Search and make *no reference* to Strategic Oscillation—even though their remove–reinsert cycle directly mirrors the one-sided constructive–destructive oscillation formulated over a decade earlier (Glover 1989; Glover 1990). Moreover, their computational experiments compare ALNS exclusively against a single-operator LNS configuration and the constraint-programming LNS hybrid of Bent and Van Hentenryck (2003), conducting no direct experimental comparison with any TS-based or SO method. Similarly, Pisinger and Røpke (2010) cite Glover’s ejection chains (Glover 1992) under variable-depth methods and mention history-based destroy operators, yet omit Strategic Oscillation from their taxonomy of very large-scale neighborhood search.

### 3.4.2 The “Straw-Man” TS Comparison in Yi et al. (2026)

In Section 5.2 of Yi et al. (2026), the authors benchmark standard ALNS (and subsequently ALNS-UC and CALNS-UC) against four classical metaheuristics—LNS, VNS, SA, and Tabu Search—and conclude that ALNS substantially outperforms TS on medium- and large-scale C-SDVRPTW instances. Crucially, however, their TS baseline is drawn directly from Potvin et al. (1996), a thirty-year-old basic VRPTW tabu search heuristic predating modern adaptive memory designs, strategic oscillation, scatter search, and path relinking. Furthermore, Yi et al. (2026) explicitly note that none of their feasibility-checking or caching accelerations were provided to the TS baseline.

Comparing a heavily engineered 2026 ALNS algorithm against a stripped-down 1996 TS implementation is a textbook “straw-man” comparison. By contrast, a far stronger TS-based benchmark for time-windowed vehicle routing had already been established twenty years earlier by Russell and Chiang (2006), who developed a Scatter Search framework for the VRPTW integrating reactive tabu search, a tabu search with an advanced recovery mechanism, common-arc combination, and set-covering improvement—achieving solution quality competitive with the leading VRPTW metaheuristics of its era.

### 3.4.3 Domain Mismatch in Li et al. (2026)

In Section VI-B of Li et al. (2026), the authors compare their specialized ALNS-accelerated column generation solver (ALNS-CG) for the Time-Coupled Drone Scheduling Problem against a “tabu search heuristic” drawn from Zhou et al. (2024). As explicitly stated in the title of Zhou et al. (2024)—*“A path relinking with Tabu search algorithm for solving hybrid flow shop scheduling problem considering multiple critical paths”*—that algorithm was engineered for multi-stage machine scheduling in hybrid flow shops, relying on critical-path block structures fundamentally unrelated to continuous-time, moving-target maritime drone routing.

Transplanting a hybrid flow shop scheduling algorithm into a time-coupled drone scheduling problem—while simultaneously denying it the Dantzig–Wolfe dual-variable guidance and KKT threshold structure granted to ALNS-CG—constitutes a severe category error. Consequently, the numerical tables in Li et al. (2026) fail to establish that ALNS-CG outperforms a properly formulated TS/SO/PR solver for TCDSP. Ironically, Zhou et al. (2024) itself demonstrates that joining Tabu Search with Path Relinking achieves state-of-the-art performance on the scheduling domain for which it was actually designed.

### 3.4.4 A Broader Pattern Across the ALNS Literature

These deficiencies are not isolated to the four core references examined above; they reflect a pervasive benchmarking pattern across the wider ALNS literature. For example, Pisinger and Røpke (2007) extended ALNS across five VRP classes using historical literature tables without acknowledging SO’s conceptual precedence or conducting head-to-head controlled comparisons with adaptive-memory SO-TS implementations. Demir et al. (2012) proposed an influential ALNS heuristic for the Pollution-Routing Problem and validated it exclusively against an exact CPLEX solver without benchmarking against any TS or SO metaheuristic. Likewise, Sacramento et al. (2019) introduced a widely cited ALNS metaheuristic for the Vehicle Routing Problem with Drones and tested it primarily against MIP bounds and simple heuristics rather than contemporary hybrid TS architectures (such as the VNS/TS framework of Schermer et al. 2019). Even recent large-scale synthesis efforts, such as the systematic review and operator ranking of ALNS for VRPs by Voigt (2025), focus strictly on internal comparisons among ALNS destroy and repair operators without situating destroy–repair search within Strategic Oscillation theory or comparing ALNS against modern SO-TS and PR/SS solvers.

# 4. Implications and Connections with Machine Learning and Reinforcement Learning

The theoretical depth and empirical record of Strategic Oscillation and TS-based strategies reviewed in Section 3 carry significant implications for modern Artificial Intelligence, particularly Machine Learning (ML) and Reinforcement Learning (RL). As deep learning and RL increasingly target high-dimensional discrete decision-making, combinatorial reasoning, and scientific discovery, many core bottlenecks faced by neural agents mirror the exact challenges that SO and adaptive memory programming were created to solve.

## 4.1 Conceptual and Algorithmic Bridges to ML and RL

1. **Boundary-Crossing Exploration for Constrained RL:** Standard RL algorithms (such as Deep Q-Networks, Proximal Policy Optimization, and Soft Actor-Critic) rely on unstructured exploration mechanisms like $\varepsilon$-greedy sampling, entropy regularization, or Gaussian action noise. In tightly constrained discrete environments where feasible trajectories occupy a vanishingly small fraction of the state-action space, unstructured exploration wastes vast sample budgets on infeasible transitions or collapses into overly conservative local policies. Incorporating *two-sided Strategic Oscillation* into constrained RL allows an agent to intentionally cross constraint boundaries to a controlled depth—gathering informative gradient and reward signals from near-feasible states—before invoking a learned or rule-based constructive recovery policy to return across the feasibility boundary into superior feasible regions.
2. **Adaptive Memory as Structured Experience Replay and Exploration Guidance:** Experience replay buffers in off-policy RL typically sample transitions uniformly or solely by temporal-difference (TD) error, which can induce catastrophic forgetting or repetitive cycling in combinatorial domains. Tabu Search’s distinction between *short-term recency memory* and *long-term transition/residence frequency memory* (Glover and Laguna 1997) provides a principled blueprint for memory-augmented replay and exploration bonuses: recency tenures prevent neural policies from oscillating fruitlessly between identical discrete states, while residence and transition frequency memories prioritize under-visited state-action attributes and penalize over-exploited basins.
3. **Persistent Attractiveness and Conditional Exclusion in Neural Combinatorial Optimization (NCO):** Modern neural combinatorial solvers (e.g., attention-based autoregressive decoders and graph neural networks) typically generate solutions greedily or via beam search, making them vulnerable to the same myopic biases observed in ALNS repair operators. Embedding Glover (2000)’s *persistent attractiveness* principle enables neural decoders to track high-logit candidate actions that were repeatedly favored across early decoding steps yet left unselected, systematically seeding diverse multi-pass rollouts. Similarly, *conditional exclusion memory* offers a lightweight masking mechanism during autoregressive generation to forbid previously unproductive combinations of discrete choices without retraining network weights.
4. **Probabilistic Tabu Search and Path Relinking in Policy and Solution Spaces:** Whereas ALNS and many RL-assisted destroy–repair heuristics inject naive uniform noise into operator selection, *Probabilistic Tabu Search* (Glover 1989) aligns naturally with temperature-scaled, memory-conditioned policy distributions (e.g., Boltzmann policies modulated by frequency and marginal conditional validity). Furthermore, *Path Relinking* and *Scatter Search* inspire structured trajectory interpolation between elite rollouts discovered by RL agents—bridging disconnected high-reward solutions in discrete action spaces much more effectively than random genetic crossover or undirected Monte Carlo Tree Search.

## 4.2 High-Impact Frontier Applications

Two prominent domains at the frontier of AI research illustrate how SO and TS-based frameworks can substantially elevate ML and RL performance:

### 4.2.1 AI-Driven Chip Design (Electronic Design Automation)

Modern semiconductor floorplanning, macro placement, standard-cell legalization, and global routing constitute massive, tightly coupled combinatorial optimization problems governed by rigid physical, electrical, timing-slack, wirelength, and thermal constraints. While deep reinforcement learning frameworks have demonstrated promise in learning transferable macro placement policies (Mirhoseini et al. 2021), purely neural RL placers frequently struggle to maintain overlap-free legality, minimize routing congestion, and escape suboptimal macro clusters without heavy manual post-processing.

SO and TS-based strategies directly address these failure modes. A hybrid RL–SO placement architecture can treat congestion, overlap, and timing-slack limits as oscillation boundaries: during a destructive excursion, the solver intentionally allows controlled macro overlaps or temporary timing violations to dismantle congested regions, guided by long-term frequency memory identifying chronically congested nets and *conditional exclusion memory* preventing incompatible macro pairs from co-locating. A constructive recovery phase, informed by neural value estimates and *marginal conditional validity*, then legalizes the layout into a strictly routable configuration. Integrating Path Relinking across elite Pareto-efficient layouts (balancing power, performance, and area) further enables systematic discovery of superior chip architectures that gradient-based or greedy RL policies miss.

### 4.2.2 Molecular Folding, Protein Design, and De Novo Drug Discovery

De novo drug design, ligand docking, and conformational molecular folding require searching astronomically large, rugged discrete–continuous spaces subject to strict chemical valency, stereochemical, steric, thermodynamic stability, and synthetic accessibility constraints. Generative AI architectures—such as variational autoencoders, autoregressive graph transformers, and equivariant diffusion models—regularly suffer from mode collapse, generation of chemically invalid or unsynthesizable molecules, and inability to navigate narrow feasibility corridors separating active pharmacophores.

Embedding SO and TS-based adaptive memory into molecular optimization resolves these limitations in two ways. First, in molecular graph generation, destructive–constructive SO can systematically dismantle unstable or toxic functional groups (destructive phase) and reconstruct ring systems or side chains (constructive phase) guided by *persistent attractiveness* (retaining chemical motifs repeatedly correlated with high binding affinity across prior passes) and *conditional exclusion memory* (forbidding steric clashes or incompatible substituent combinations). Second, in conformational energy minimization and protein folding, two-sided Strategic Oscillation can temporarily relax steric clash penalties to tunnel across high-energy conformational barriers that trap gradient descent and simulated annealing, using adaptive tabu tenures to prevent conformational cycling while returning to physically valid low-energy folds.

## 4.3 How the AI Community Can Benefit from SO and TS-Based Approaches

The dominant paradigm of modern Artificial Intelligence rests on continuous representation learning and stochastic gradient descent. While extraordinarily effective for perception, pattern recognition, and statistical generalization, purely neural architectures are structurally ill-equipped to enforce hard discrete constraints, maintain exact long-horizon logical consistency, or guarantee systematic coverage of non-convex combinatorial landscapes. Attempting to force combinatorial constraints into differentiable loss functions through soft penalty weights routinely yields infeasible outputs, brittle hyperparameter sensitivity, and poor out-of-distribution generalization.

The AI community can benefit from the ability of SO and TS-based approaches to supply the complementary intelligence that deep learning lacks: rigorous, memory-driven discrete search, principled handling of hard feasibility boundaries via one- and two-sided oscillation, explicit anti-cycling and structured diversification mechanisms, and elite trajectory recombination via Path Relinking and Scatter Search. Rather than viewing neural networks and combinatorial metaheuristics as competing paradigms, the highest-leverage frontier for AI lies in tightly integrated neuro-symbolic hybrids—where ML and RL models provide rapid learned representations, surrogates, and structural priors, while SO and TS-based adaptive memory frameworks orchestrate disciplined exploration, constraint satisfaction, and global optimization.

# 5. Conclusion

This comparative review has examined the methodological foundations, computational evidence, and broader scientific implications of Strategic Oscillation (SO), Tabu Search (TS)-based approaches, and Adaptive Large Neighborhood Search (ALNS). Through a detailed analysis of foundational and contemporary ALNS studies (Røpke and Pisinger 2006; Pisinger and Røpke 2010; Yi et al. 2026; Li et al. 2026) alongside core and modern SO/TS-based literature (Glover and Laguna 1997; Glover 2000; García-Martínez et al. 2014; Lozano et al. 2014; Wang et al. 2018; Wu et al. 2019; Wei et al. 2023), several overarching conclusions emerge:

1. **Theoretical Subsumption:** The “destroy and repair” cycle popularized by ALNS is not an independent search paradigm, but rather a simplified instance of one-sided constructive–destructive Strategic Oscillation introduced years earlier within Tabu Search. Furthermore, ALNS’s randomized and myopic repair operators constitute less general approximations of Probabilistic Tabu Search and adaptive-memory constructive procedures.
2. **Superiority of Adaptive Memory and Boundary Traversal:** By uniting short-term recency memory, long-term transition and residence frequency memory, persistent attractiveness, marginal conditional validity, conditional exclusion memory, two-sided feasibility boundary crossing, Path Relinking, and Scatter Search, SO and TS-based frameworks achieve strategic depth beyond the operator-weight roulette wheel of ALNS.
3. **Need for Rigorous Empirical Benchmarking:** Computational comparisons reported in prominent ALNS papers frequently omit SO/TS baselines altogether (Røpke and Pisinger 2006; Demir et al. 2012; Sacramento et al. 2019), pit modern ALNS variants against obsolete 1990s TS heuristics (Yi et al. 2026), or compare against TS algorithms designed for unrelated problem domains (Li et al. 2026). Rectifying these methodological distortions is essential for scientifically valid progress in metaheuristic research.
4. **Synergy with Modern AI:** The memory-driven, boundary-crossing principles of SO and TS-based methods directly remedy core exploration and constraint-handling weaknesses in ML and RL, unlocking transformative opportunities in AI-driven chip design, molecular folding, drug discovery, and broader discrete reasoning systems.

On a constructive note, the rapid proliferation of ALNS studies over the past two decades is genuinely valuable to the optimization community: it provides extensive empirical confirmation that a remarkably broad spectrum of complex transportation, routing, logistics, and scheduling applications responds favorably to destructive–constructive solution processes. More importantly, however, because Strategic Oscillation and TS-based strategies provide more general and more adaptive search architectures than ALNS—including memory mechanisms that remain only partially tapped even in leading SO implementations—they establish a rigorous foundation for future research across both classical combinatorial optimization and emerging AI-integrated domains, offering a pathway to substantially stronger results.

## Appendix: extracts from the TS book on SO

Strategic Oscillation shows up in several places in the TS book, but primarily in Chapter 4, under its own heading, and in Chapter 10 under the heading of Diversification Approaches. The repeated reference to SO in the book reflects its connection with the adaptive memory focus of TS and establishes a partnership between SO and the two other chief TS-Based strategies of Path Relinking and Scatter Search.

The following extracts have eliminated material that doesn’t directly involve links to ALNS. In addition, for conciseness, figures used for illustration have been excluded and their discussions have been replaced by paraphrases.

### Preliminary reference to SO in Chapter 1 of the TS book.

The strategic oscillation approach of tabu search illustrates the intimate relationship between changes in neighborhood and changes in evaluation. A standard neighborhood that allows moves only among feasible solutions is enlarged by this approach to encompass infeasible solutions. The search is then strategically driven to cross the feasibility boundary to proceed into the infeasible region. After a selected depth is reached, the search changes direction to drive back toward feasibility, and upon crossing the feasibility boundary similarly continues in the direction of increased feasibility. (One-sided oscillations are employed in some variants to remain predominantly on a particular side of the boundary.) To guide these trajectories, the approach modifies customary evaluations to take account of the induced direction of movement and the region in which the movement occurs. The result generates a controlled behavior that exploits the theme of non-monotonic exploration.

By the logical restructuring theme of tabu search, constructive moves are complemented by creating associated destructive moves, allowing the oscillation to proceed constructively to (and beyond) a stipulated boundary, and then to reverse direction to proceed destructively to various depths, in alternating waves. Transition moves permit refinements at varying levels of construction and destruction.

The perspective that restricts attention only to transition moves is gradually eroding, as researchers are coming to recognize that such a restriction can inhibit the development of effective methods. However, there remain pockets where this recognition is slow to dawn. (For example, methods that alternate between construction and transition moves – affording a simple subset of options provided by strategic oscillation – have recently been characterized in a segment of the literature as a "new development.")

## Extract from Chapter 4

### 4.4 Strategic Oscillation

Strategic oscillation is closely linked to the origins of tabu search and provides a means to achieve an effective interplay between intensification and diversification over the intermediate to long term. We have briefly sketched some of the features of the approach in Chapter 1. The recurring usefulness of this approach documented in a variety of studies (such as a number of those reported in Chapter 8) warrants a more detailed examination of its characteristics.

Strategic oscillation operates by orienting moves in relation to a critical level, as identified by a stage of construction or a chosen interval of functional values. Such a critical level or *oscillation boundary* often represents a point where the method would normally stop. Instead of stopping when this boundary is reached, however, the rules for selecting moves are modified, to permit the region defined by the critical level to be crossed. The approach then proceeds for a specified depth beyond the oscillation boundary and turns around. The oscillation boundary again is approached and crossed, this time from the opposite direction, and the method proceeds to a new turning point.

The process of repeatedly approaching and crossing the critical level from different directions creates an oscillatory behavior, which gives the method its name. Control over this behavior is established by generating modified evaluations and rules of movement, depending on the region navigated and the direction of search. The possibility of retracing a prior trajectory is avoided by standard tabu search mechanisms, like those established by the short-term memory functions.

A simple example of this approach occurs for the multidimensional knapsack problem, where values of zero-one variables are changed from 0 to I until reaching the boundary of feasibility. The method then continues into the infeasible region using the same type of changes, but with a modified evaluator. After a selected number of steps, the direction is reversed by choosing moves that change variables from I to 0. Evaluation criteria to drive toward improvement vary according to whether the movement occurs inside or outside the feasible region (and whether it is directed toward or away from the boundary), accompanied by associated restrictions on admissible changes to values of variables. The turnaround towards feasibility can also be triggered by a maximum infeasibility value, which defines the depth of the oscillation beyond the critical level (i.e., the feasibility boundary).

A somewhat different type of application occurs for graph theory problems where the critical level represents a desired form of graph structure, capable of being generated by progressive additions (or insertions) of basic elements such as nodes, edges, or subgraphs. One type of strategic oscillation approach for this problem results by a constructive process of introducing elements until the critical level is reached and then introducing further elements to cross the boundary defined by the critical level. The current solution may change its structure once this boundary is crossed (as where a forest becomes transformed into a graph that contains loops), and hence a different neighborhood may be required, yielding modified rules for selecting moves. The rules again change in order to proceed in the opposite direction, removing elements until again recovering the structure that defines the critical level.

In the Min *k*-Tree problem illustrated in Chapter 1, for example, edges can be added beyond the critical level defined by *k.* Then a rule to delete edges must be applied. The rule to delete edges will typically be different in character from the one used for adding (i.e., will not simply be its "inverse"). In this case, all feasible solutions lie on the oscillation boundary, since any deviation from this level results in solutions with more or less than k edges.

Such rule changes are typical features of strategic oscillation and provide an enhanced heuristic vitality. The application of different rules may be accompanied by crossing a boundary to different depths on different sides. An option is to approach and retreat from the boundary while remaining on a single side, without crossing (i.e., electing a crossing of "zero depth").

These examples constitute a constructive/destructive type of strategic oscillation, where constructive steps "add" elements (or set variables to 1) and destructive steps "drop" elements (or set variables to 0). (Types of TS memory structures for add / drop moves discussed in Chapter 2 and 3 are relevant for such procedures.) In these approaches it is frequently important to spend additional search time in regions close to the critical level, and especially to spend time at the critical level itself. This may be done by inducing a sequence of tight oscillations about the critical level, as a prelude to each larger osciIlation that proceeds to a greater depth. Alternately, if greater effort is permitted for evaluating and executing each move, the method may use exchange moves to stay at the critical level for longer periods. In the case of the Min *k*-Tree problem, for example, once the oscillation boundary has been reached, the search can stay on it by performing swap moves (either of nodes or edges). An option is to use such exchange moves to proceed to a local optimum each time the critical level is reached.

When the level or functional values refer to degrees of feasibility and infeasibility, a vector-valued function associated with a set of problem constraints can be used to control the oscillation. Controlling the search by bounding this function can be viewed as manipulating a parameterization of the selected constraint set, allowing tradeoffs between degrees of violation of different component constraints.

### 4.4. 1 *Strategic Oscillation Patterns and Decisions*

Strategic oscillation may be viewed as composed of two interacting sets of decisions, one at a macro level and one at a micro level.

*Macro level decisions*

1. Select an oscillation guidance function.
2. Choose a target level for the function.
3. Choose a pattern of oscillation.

*Micro level decisions.*

1. Choose a target rate of change (for moving toward or away from the target level).
2. Choose a target band of change.
3. Identify aspiration criteria to override target restrictions.

We discuss these two types of decisions in sequence.

**Macro Level Decisions**.

The oscillation guidance function of the first macro level decision corresponds to the element controlled, e.g., tabu restrictions, infeasibility penalties, or the objective function. (More precisely, the function provides a measure of this element that permits control to be established.) In the second decision at the macro level, a variety of target levels are possible, and their form is often determined by the problem setting. For example, in an alternating process of adding or deleting edges in a graph, the target can be the stage at which the current set of edges creates a spanning tree. Similarly in a process of assigning (and unassigning) jobs to machines, the target can be the stage at which a complete assignment is achieved. Each of these can be interpreted as special cases of the situation where the target constitutes a boundary of feasibility, approached from inside or outside. (For a variety of scheduling problems, it is natural to approach the boundary – a complete schedule – only from one side, progressively building a schedule and then choosing moves to dismantle it, in alternating waves.) In some instances, the target may appropriately be adaptive, as by representing the average number of employees on duty in a set of best workforce schedules. Such a target gives a baseline for inducing variations in the search, and does not necessarily represent an ideal to be achieved.

The pattern of oscillation at a macro level deals with features such as the depth by which the search goes beyond the target in a given direction, and more generally the way in which the depth varies over time.

*Short term strategies*. A type of oscillation pattern often employed in short term tabu search strategies adopts an aggressive approach to the target, in some cases slowing the rate of approach and spending additional time at levels that lie in the near vicinity of the target. When accompanied by a policy of closely hugging the target level once it is attained, the pattern is an instance of an *intensification strategy.*

The relatively larger times at or near the target, in contrast to the periodic steps that drive the search somewhat farther away, are often more pronounced than shown in this diagram. On the other hand, the variable distance to which the search is propelled away from the target is generally made larger when frequency measures indicate that specific subsets of attributes are unproductively "hogging the action" at the target level.

The oscillations that occur above and below the target may be replaced by oscillations on a single side of the target. Over a longer duration, for example, the pattern may predominantly focus on one side and then the other or may alternate periods of such a one-sided focus with periods of a more balanced focus.

Patterns that represent intensification strategies generally benefit by introducing some variation over the near to intermediate term. Other simple types of variation predominantly hug the target level and hence qualify as intensification strategies. Evidently, intensification patterns with greater degrees of variability can easily be created, as by using pseudo randomization to sequence their components.

The simpler types of intensification are not required to make recourse to memory, except to keep track of the current phase of a pattern being executed. Nevertheless, the use of TS memory structures enhances the ability to ferret out and focus on regions judged to be strategically important.

*Altering Choice Rules*. Intensification processes that alter choice rules to encourage the incorporation of particular attributes – or at the extreme, that lock such attributes into the solution for a period – can be viewed as designs for exploiting *strongly determined* and *consistent* variables. A strongly determined variable is one that cannot change its value in a given high-quality solution without seriously degrading quality or feasibility, while a consistent variable is one that frequently takes on a specific value or a highly restricted range of values) in good solutions. The development of useful measures of strength and consistency is critical to exploiting these notions, particularly by accounting for tradeoffs determined by context. However, straightforward uses of frequency-based memory for keeping track of consistency, sometimes weighted by elements of quality and influence, have produced methods with very good performance outcomes.

An example of where these kinds of approaches are also beginning to find favor in other settings occurs in recently developed variants of genetic algorithms for sequencing problems. The more venturesome of these approaches are coming to use special forms of "crossover" to assure offspring will receive attributes shared by good parents, thus incorporating a type of intensification based on consistency.

Extensions of such procedures using TS ideas of identifying elements that qualify as consistent and strongly determined according to broader criteria – and making direct use of memory functions to establish this identification – provide an interesting area for investigation.

*Longer term processes*. Following the type of progression customarily found beneficial in tabu search, longer term processes may explicitly introduce supplemental diversification strategies into the oscillation pattern. When oscillation is based on constructive and destructive processes, the repeated application of constructive phases (rather than moving to intermediate levels using destructive moves) embodies an extreme type of oscillation that is analogous to a restart method. In this instance the restart point is always the same (i.e., a null state) instead of consisting of different initial solutions, and hence it is important to use choice rule variations to assure appropriate diversification.

A connection can also be observed between an extreme version of strategic oscillation – in this case a relaxed version – and the class of procedures known as *perturbation* approaches. An example is the subclass known as "large-step simulated annealing" or "large-step Markov chain" methods. Such methods try to drive an SA procedure (or an iterated descent procedure) out of local optimality by propelling the solution a greater distance than usual from its current location.

Perturbation methods may be viewed as loosely structured procedures for inducing oscillation, without reference to intensification and diversification and their associated implementation strategies. Similarly, perturbation methods are not designed to exploit tradeoffs created by parametric variations in elements such as different types of infeasibility, measures of displacement from different sides of boundaries, etc.

In SO, by contrast, the search path will not generally conform to precisely staged levels of a functional, but more usually will lie in regions with partial overlaps. (This feature is taken into account in the micro level decisions, examined in the next subsection.) Further, in customary approaches where diversification phases are linked with phases of intensification, the patterns of hovering about the target level are sometimes accompanied by hovering as well at other levels, which serves to exploit a notion called the Proximate Optimality Principle or POP. According to this notion, good solutions at one level can often be found *close to* good solutions at an adjacent level. (E.g., only a modest number of steps will be required to reach good solutions at one level from those at another.)

The challenge is to identify oscillation parameters and levels that will cause this potential relationship to become manifest. In strategies for applying the POP notion, the transition from one level to another is normally launched from a chosen high-quality solution, rather than from the last solution generated before the transition is made.

The POP notion implies a form of connectivity for the search space that may be usefully exploited by the tabu search strategy called *path relinking*, which provides an important means for enhancing the outcomes of strategic oscillation. Path relinking, as elaborated in Section 4.5, gives a way to refine strategic oscillation by choosing elite solutions from different levels and joining them by new trajectories that pass through the target level. Elite solutions from the target level itself likewise provide a basis for path relinking processes to launch new searches at this level.

That is, path relinking trajectories which are guided by elite solutions, whether deterministically or probabilistically, are likely to go through regions where new elite solutions reside, provided appropriate neighborhood definitions are used. The result is a type of focused diversification that is more effective than "sampling."

**Micro Level Decisions**.

The decision of selecting a target rate of change for strategic oscillation is placed at a micro level because it evidently involves variability of a particularly local form. Figure 4.8 illustrates three alternative rates of change, ranging from mildly to moderately aggressive, The issue of using target rates as a component of search strategy may seem evident, but its significance is often overlooked in other types of search frameworks. (For example, in simulated annealing, all improving moves are considered of equal status.)

When the parameter of oscillation is related to values of the objective function, tabu search normally prescribes aggressive changes, seeking the greatest improvement or least dis-improvement possible. Such an approach applies chiefly to intensification phases and may be tempered or even reversed in diversification phases. More precisely, as previously emphasized, the notion of seeking aggressive (best or near best) changes is qualified in tabu search by specifying that the meaning of *best* varies in different settings and search phases, where rates of change constitute one of the components of this varying specification. This may be viewed as constituting another level of oscillation, which likewise is applied adaptively rather than subjected to monotonic control.

Accompanying the target rate of change is the micro level decision of choosing a target band of change, which sets boundaries on deviations from the target rate. The lines of the preceding diagrams, as noted earlier, should be interpreted as having a certain breadth (so that the lower limit of one segment may overlap with the upper limit of the next), and the target band of change is introduced to control this breadth. Targeted rates and bands are not determined independently of knowledge about accessible solutions, but are based on exploring the current neighborhood to determine the possibilities available.

Finally, aspiration criteria at the micro level permit the controls previously indicated to be abandoned if a sufficiently attractive alternative emerges, such as a move that leads to a new best solution, or to a solution that is the best one encountered at the current oscillation level.

### *4.7.3 Critical Event Memory*

Strategic oscillation offers an opportunity to make particular use of both short term and long tenn frequency-based memory.

Frequency-based memory is useful in strategic oscillation where critical events are chosen to be those of generating a complete (feasible) construction, or in general of reaching the targeted boundary (or a best point within a boundary region). Instead of using a customary recency-based TS memory at each step of an oscillating pattern, greater flexibility results by disregarding tabu restrictions until reaching the turning point, where the oscillation process alters its course to follow a path toward the boundary.

As previously noted, the proximate optimality principle (POP) stipulates that good solutions at one level are likely to be found close to good solutions at an adjacent level, and it applies to both simple and compound moves. The term "level" can refer to a stage of a constructive or destructive process or can refer to a given measure of distance from a specified boundary. An important part of the idea is the intuition that in a constructive or destructive process – as in generating new starting solutions, or as in applying strategic oscillation – it can often be worthwhile to seek improvements at a given level before going to the next level.

The basis for this intuition is as follows. Moves that involve (or can be interpreted as) passing from one level to another are based chiefly on knowledge about the solution and the level from which the move is initiated but rely on an inadequate picture of interactions at the new level. Consequently, features can become incorporated into the solution being generated that introduce distortions or undesirable sub-assemblies. Moreover, if these are not rectified, they can build on themselves – since each level sets the stage for the next, i.e., a wrong move at one level changes the identity of moves that look attractive at the next level. Consequently, there will be a tendency to make additional wrong moves, each one reinforcing those made earlier. Eventually, after several levels of such a process, there may be no way to alter earlier improper choices without greatly disrupting the entire construction. As a result, even the application of an improvement method to the resulting solution may find it very hard to correct for the previous bad decisions.

The POP notion is therefore exploited in tabu search by remaining at each successive level for a chosen number of iterations, and then restoring the best solution found to initiate a move to the next level. For example, a level may be characterized by compelling values of a function to fall in a given range, or by requiring a given number of elements to be included in a partial construction. Then the process can be controlled to remain at a specified level by employing a neighborhood whose moves maintain the functional values (or number of elements) within the specified limits.

The POP notion additionally supports the idea of applying restarting strategies and strategic oscillation approaches by pausing at periodic intervening levels of construction and destruction in order to "clean up" the solution at those levels. Such an approach is not limited in application to constructive and destructive processes but can also be applied to other forms of strategic oscillation. Further, the process of "pausing" at a particular level can consist of performing a tight series of strategic oscillations at this level.

# Extract from Chapter 10

## 10.4 Diversification Approaches

Diversification processes in some tabu search implementations have been applied in ways that limit their effectiveness, due to overlooking the fact that diversification is not just "random" or "impulsive," but depends on a purposeful blend of memory and strategy.

Accordingly, it is important to account for elements such as how often, to what extent, and how recently, particular constraints have been violated, in order to determine weights that produce more effective valuations. The implicit *learning effects* that underlie such uses of recency, frequency and influence are analogous to those that motivate the procedures used for diversification (and intensification) in tabu search. Early strategic oscillation approaches exploited this principle by driving the search to various depths outside (and inside) feasibility boundaries, and then employing evaluations and directional search to move toward preferred regions.

In the same way that these early strategies bring diversification and intensification together as part of a continuously modulated process, it is important to stress that these two elements should be interwoven in general. A common mistake in many TS implementations is to apply diversification without regard for intensification. "Pure" diversification strategies are appropriate for truly long-term strategies, but over the intermediate term, diversification is generally more effective if it is applied by heeding information that is also incorporated in intensification strategies. In fact, intensification by itself can sometimes cause a form of diversification, because intensifying over part of the space allows a broader search of the rest of the space. A few relevant concerns are as follows.

### *10.4.1 Diversification and Intensification Links*

A simple and natural diversification approach is to keep track of the frequency that attributes occur in non-elite solutions, as opposed to solutions encountered in general, and then to periodically discourage the incorporation of attributes that have modest to high frequencies (giving greater penalties to larger frequencies). The reference to non-elite solutions tends to avoid penalizing attributes that would be encouraged by an intensification strategy.

More generally, for a first level balance, an Intermediate Term Memory matrix may be used, where the high frequency items in elite solutions are not penalized by the long term values, but may even be encouraged. The tradeoffs involved in establishing the degree of encouragement, or the degree of reducing the penalties, represents an area where a small amount of preliminary testing can be valuable. This applies as well to picking thresholds to identify high frequency items. (Simple guesses about appropriate parameter values can often yield benefits, and tests of such initial guesses can build an understanding that leads to increasingly effective strategies. )

By extension, if an element has never or rarely been in a solution generated, then it should be given a higher evaluation for being incorporated in a diversification approach if it was "almost chosen" in the past but didn't make the grade. This observation has not been widely heeded, but is not difficult to implement, and is relevant to intensification strategies as well. The relevant concerns are illustrated in the discussion of "Persistent Attractiveness" and "Persistent Voting" in Chapter 7 of this book.

### *10.4.2 Implicit Conflict and the Importance* of *Interactions*

Current evaluations also should not be disregarded while diversification influences are activated. Otherwise, a diversification process may bring elements together that conflict with each other, make it harder rather than easier to find improved solutions.

For example, a design that gives high penalties to a wide range of elements, without considering interactions, may drive the solution to avoid good combinations of elements. Consequently, diversification – especially in intermediate term phases – should be carried out for a limited number of steps, accompanied by watching for and sidestepping situations where indiscriminately applying penalties would create incompatibilities or severe deterioration of quality. To repeat the theme: even in diversification, attention to quality is important. And as in medical remedies, sometimes small doses are better than large ones. Larger doses (i.e., more radical departures from previous solutions) which are normally applied less frequently, can still benefit by coordinating the elements of quality and change.

## 10.5 Strategic Oscillation over Choice Rules and Neighborhoods

A considerable amount has been written on strategic oscillation and its advantages. However, one of the uses of this approach that is frequently overlooked involves the idea of oscillating among alternative choice rules and neighborhoods.

As stressed in Chapter 4, an important aspect of strategic oscillation is the fact that there naturally arise different types of moves and choice rules that are appropriate for negotiating different regions and different directions of search. Thus, for example, there are many constructive methods in graph and scheduling problems, but strategic oscillation further leads to the creation of complementary "destructive methods" which can operate together with their constructive counterparts. Different criteria emerge as relevant for selecting a move to take on a constructive step versus one to take on a destructive step. Similarly, different criteria apply according to whether moves are chosen within a feasible region or outside a feasible region (and whether the search is moving toward or away from a feasibility boundary).

The variation among moves and evaluations introduces an inherent vitality into the search that provides one of the sources underlying the success of strategic oscillation approaches. This reinforces the motivation to apply strategic oscillation to the choice of moves and evaluation criteria themselves, selecting moves from a pool of possibilities according to rules for transitioning from one choice to another. In general, instead of picking a single rule, a process of invoking multiple rules provides a range of alternatives that run all the way from "strong diversification" to "strong intensification."

This form of oscillation has much greater scope than may at first be apparent, because it invokes the possibility of simultaneously integrating decision rules and neighborhoods, rather than only visiting them in a strategically determined sequence. Basic considerations of such integration are described in Section 1.8 of Chapter 1 and are elaborated in the discussion of Persistent Voting in Chapter 7.

Such concepts are beginning to find counterparts in investigations being launched by the computer science community. The "agent" terminology is being invoked in such applications to characterize different choice mechanisms and neighborhoods as representing different agents. Relying on this representation, different agents then are assigned to work on (or "attack") the problem serially or in parallel. The CS community has begun to look upon this as a significant innovation – unaware of the literature where such ideas were introduced a decade or more ago – and the potential richness and variation of these ideas still seems not to be fully recognized.

For example, there have not yet been any studies that consider the idea of "strategically sequencing" rules and neighborhoods, let alone those that envision the notion of parametric integration. The further incorporation of adaptive memory structures to enhance the application of such concepts also lies somewhat outside the purview of most current CS proposals. At the same time, however, TS research has also neglected to conduct empirical investigations of the broader possibilities. This is clearly an area that deserves fuller study.